\documentclass[12pt]{article}
\usepackage{lmodern}
\usepackage{microtype}

\usepackage[english]{babel}
\usepackage[all]{xy}
\usepackage{fancyhdr}
\usepackage{setspace, amsmath, amsthm, amssymb, amsfonts, amscd, epic, graphicx, ulem, dsfont}
\usepackage{amsthm}
\usepackage[T1]{fontenc}
\usepackage{cases}
\usepackage{graphicx}
\usepackage{float}
\newtheorem{theorem}{Theorem}[section]

\newtheorem{proposition}{Proposition}[section]

\newtheorem{conjecture}{Conjecture}[section]
\newtheorem{remark}{Remark}[section]

\makeatletter

\@addtoreset{equation}{section}
\makeatother

\title{Bi-$p$-Harmonic Submanifolds of Space Forms}

\author{
Khadidja Mouffoki\footnote{University Mustapha Stambouli Mascara, Faculty of Exact Sciences, Mascara 29000, Algeria. Email: khadidja.mouffoki@univ-mascara.dz}
and
Ahmed Mohammed Cherif\footnote{University Mustapha Stambouli Mascara, Faculty of Exact Sciences, Mascara 29000, Algeria. Email: a.mohammedcherif@univ-mascara.dz}}
\date{}

\begin{document}
	\maketitle
	
\begin{abstract}
We study bi-$p$-harmonic submanifolds of space forms. Starting from the invariant equations satisfied by the canonical inclusion, we show that a pseudo-umbilical bi-$p$-harmonic submanifold with $m\neq 2p$ has constant mean curvature and is minimal when the ambient curvature $c$ is nonpositive. We also give a necessary condition on the mean curvature of CMC proper bi-$p$-harmonic submanifolds of spheres. For $c\leq 0$, we prove that a compact submanifold is bi-$p$-harmonic if and only if it is minimal, and that the same equivalence holds for complete non-compact submanifolds under an integrability condition on the mean curvature. This provides a partial answer to a generalized global version of Chen's biharmonic conjecture. Finally, we show that every bi-$p$-harmonic surface in $\mathbb{R}^3$ is minimal. Motivated by these results, we formulate two conjectures: first, every bi-$p$-harmonic submanifold of a space form $N(c)$ with $c\leq 0$ is minimal; second, every bi-$p$-harmonic submanifold of the sphere $\mathbb{S}^n$ has constant mean curvature.
\begin{flushleft}
\end{flushleft}
\end{abstract}
	
\section{Introduction}
The theory of $p$-harmonic maps extends the classical theory of harmonic maps \cite{ES} in a natural way. A smooth map $\varphi:(M,g)\to(N,h)$ between Riemannian manifolds is called $p$-harmonic if it is a critical point of the $p$-energy functional
\begin{equation}\label{eq1.1A}
E_p(\varphi;D)=\frac{1}{p}\int_{D} |d\varphi|^p\,v_g,
\end{equation}
for every compact domain $D\subset M$, where $p\geq2$. The corresponding Euler--Lagrange equation is the vanishing of the $p$-tension field,
\begin{equation}\label{eq1.1B}
\tau_p(\varphi)=\operatorname{div}^M\big(|d\varphi|^{p-2}d\varphi\big).
\end{equation}
Hence $\varphi$ is $p$-harmonic if and only if $\tau_p(\varphi)=0$. For more details and developments on $p$-harmonic maps, we refer the reader to \cite{BG,BI,ali}.\\
Several higher-order generalizations of $p$-harmonic maps have been studied in the literature. In particular, bi-$p$-harmonic maps provide a natural extension of both harmonic and biharmonic maps \cite{Jiang,YX}. A smooth map $\varphi:(M,g)\to(N,h)$ is called bi-$p$-harmonic if it is a critical point of the bi-$p$-energy functional \cite{cherif2}
\begin{equation}\label{eq1.2}
E_{p,2}(\varphi;D)=\frac{1}{2}\int_D |\tau_p(\varphi)|^2\,v_g,
\end{equation}
for every compact domain $D\subset M$. For $p=2$ one recovers the biharmonic maps.
The first variation formula of $E_{p,2}$ was established in \cite{cherif2}. Let $\{\varphi_t\}$ be a smooth variation of $\varphi$ with compact support. Then
\[
\frac{d}{dt}E_{p,2}(\varphi_t;D)\Big|_{t=0}
=-\int_D h\big(v,\tau_{2,p}(\varphi)\big)\,v_g,
\]
where $v=\frac{d\varphi_t}{dt}\big|_{t=0}$ is the variation vector field and $\tau_{2,p}(\varphi)$ is the bi-$p$-tension field given by
\begin{align}\label{eq1.4}
\tau_{2,p}(\varphi)&=-|d\varphi|^{p-2}\operatorname{trace}_gR^{N}(\tau_{p}(\varphi),d\varphi)d\varphi
-\operatorname{trace}_g\nabla^\varphi\big(|d\varphi|^{p-2}\nabla^\varphi \tau_{p}(\varphi)\big)\nonumber\\
&\quad-(p-2)\operatorname{trace}_g\nabla^\varphi\big(\langle\nabla^\varphi\tau_{p}(\varphi),d\varphi\rangle|d\varphi|^{p-4}d\varphi\big).
\end{align}
Consequently, a smooth map is bi-$p$-harmonic if and only if $\tau_{2,p}(\varphi)=0$.\\
We now apply this framework to submanifolds. Let $M$ be an $m$-dimensional submanifold of a Riemannian manifold $(N,h)$, and let $\mathbf{i}:(M,g)\hookrightarrow (N,h)$ be the canonical inclusion, where $g$ is the induced metric \cite{baird,ON}. A submanifold $(M,g)$ is called $p$-harmonic if $\tau_p(\mathbf{i})=0$, and bi-$p$-harmonic if $\tau_{2,p}(\mathbf{i})=0$. A bi-$p$-harmonic submanifold which is not $p$-harmonic is called proper bi-$p$-harmonic. When $p=2$, the question of whether every biharmonic submanifold of a space form of nonpositive curvature is minimal is the well-known Chen biharmonic conjecture \cite{chen}.\\
The aim of this paper is to study bi-$p$-harmonic submanifolds of space forms. We first recall the invariant equations characterizing bi-$p$-harmonic submanifolds of a space form $N(c)$ (Theorem \ref{th4}) \cite{MM1}. Using them, we show that a pseudo-umbilical bi-$p$-harmonic submanifold with $m\neq 2p$ has constant mean curvature, and is minimal when $c\le 0$ (Proposition \ref{prop-pseudo}). We also prove that a CMC proper bi-$p$-harmonic submanifold of the sphere $\mathbb{S}^n$ satisfies $|H|^2\in\big(0,\frac{1}{p-1}\big]$ (Theorem \ref{th-cmc}). For $c\le 0$, a compact submanifold is bi-$p$-harmonic if and only if it is minimal (Theorem \ref{th-compact}), and the same conclusion holds for complete non-compact submanifolds under an integrability condition on $|H|$ (Theorem \ref{th-complete}), which gives a partial answer to a generalized global version of Chen's conjecture. Finally, for hypersurfaces we recall the intrinsic characterization of bi-$p$-harmonicity in terms of the mean curvature function (Theorem \ref{th-hypersurface}) \cite{MM2}. As an application, we show that every bi-$p$-harmonic surface of $\mathbb{R}^3$ is minimal (Theorem \ref{surface}), and we state the corresponding conjecture for hypersurfaces of $\mathbb{R}^{m+1}$ (Conjecture \ref{conj-hypersurface}).

\section{Main Results}
Let $M$ be an $m$-dimensional submanifold of a space form $N(c)$, and let $\mathbf{i}:M\hookrightarrow N(c)$ denote its canonical inclusion. Let $g$ be the metric on $M$ induced by the Riemannian metric $\langle,\rangle$ of $N(c)$. We denote by $\nabla^N$ and $\nabla^M$ the Levi-Civita connections on $N(c)$ and $(M,g)$, respectively, by $\operatorname{grad}^M$ the gradient operator on $(M,g)$, by $B$ the second fundamental form, by $A$ the shape operator, by $H$ the mean curvature vector field, by $\nabla^\perp$ the normal connection, and by $\Delta^\perp$ the Laplacian acting on the normal bundle of $(M,g)$. With this notation in place, we obtain the following results.
\begin{theorem}\label{th4}
The canonical inclusion $\mathbf{i}$ is bi-$p$-harmonic if and only if
\[
\left\{
\begin{array}{l}
\displaystyle
-\Delta^{\perp} H+\operatorname{trace}_g B\left(\cdot, A_H(\cdot)\right)-m\big[c-(p-2)|H|^2\big] H=0,\\[2ex]
2\,\operatorname{trace}_g A_{\nabla^{\perp}_{(\cdot)} H}(\cdot)+\left[p-2+\frac{m}{2}\right] \operatorname{grad}^M(|H|^2)=0.
\end{array}
\right.
\]
\end{theorem}

This result was previously established by Mouffoki and Mohammed Cherif in \cite{MM1}.\\
We recall that a submanifold is said to have constant mean curvature (CMC) if its mean curvature vector field $H$ has constant norm, i.e., if $|H|$ is constant. A submanifold $(M,g)$ of $(N,h)$ is called pseudo-umbilical if $A_H = |H|^2 I$, where $I$ denotes the identity $(1,1)$-tensor field on $M$.\\
The next proposition establishes a rigidity property for pseudo-umbilical bi-$p$-harmonic submanifolds in space forms.

\begin{proposition}\label{prop-pseudo}
Let $(M,g)$ be an $m$-dimensional pseudo-umbilical bi-$p$-harmonic submanifold of a space form $N(c)$. Assume that
$m\neq2p.$ Then $(M,g)$ is CMC, and we have
$$|\nabla^\bot H|^2+m(p-1)\,|H|^{4}-mc\,|H|^{2}=0.$$
Moreover, if $c \le 0$, then $(M,g)$ is a minimal submanifold of $N(c)$.
\end{proposition}

\begin{proof}
Using the following equation \cite{MM1}
\begin{equation}\label{th2-eq2-B}
\sum_{i=1}^m \left(\nabla^M_{e_i}A_H\right)(e_i)
=\frac{m}{2}\,\operatorname{grad}^M(|H|^2)
+\sum_{i=1}^m A_{\nabla^\perp_{e_i}H}(e_i),
\end{equation}
where $\{e_1,\ldots,e_m\}$ is an orthonormal frame on $(M,g)$, together with the identity $A_H=|H|^2 I$, the second equation of Theorem \ref{th4} becomes
$$(2p-m)\operatorname{grad}^M(|H|^{2})=0.$$
From the assumption $2p-m \neq 0$, we conclude that $|H|$ is constant. It then follows from the first equation of the bi-$p$-harmonicity condition that
$|\nabla^\perp H|^2 + m(p-1)\,|H|^{4} - mc\,|H|^{2} = 0.$ If we assume that $c \le 0$, then, since $p \ge 2$, we conclude that $(M,g)$ is a minimal submanifold.
\end{proof}


The following result gives a necessary condition on the mean curvature of CMC proper bi-$p$-harmonic submanifolds.

\begin{theorem}\label{th-cmc}
Let $M$ be a CMC proper bi-$p$-harmonic submanifold in $\mathbb{S}^n$. Then
$$|H|^2 \in \big(0,\frac{1}{p-1}\big].$$
\end{theorem}

\begin{proof}
Since $|H|$ is constant, the second equation of the bi-$p$-harmonicity condition reduces to
\[
\operatorname{trace}_g A_{\nabla^{\perp}_{(\cdot)} H}(\cdot)=0.
\]
Now, taking the inner product of the first equation of the bi-$p$-harmonicity condition with $H$, and using the fact that $|H|$ is a non-zero constant, we get
\[
|\nabla^\perp H|^2
+\big\langle \operatorname{trace}_g B(\cdot, A_H(\cdot)), H \big\rangle
- m\big[1-(p-2)|H|^{2}\big]|H|^{2}= 0.
\]
Since
$
\big\langle \operatorname{trace}_g B(\cdot, A_H(\cdot)), H \big\rangle = |A_H|^2,
$
it follows that
\[
|\nabla^\perp H|^2 + |A_H|^2
= m\big[1-(p-2)|H|^{2}\big]|H|^{2}.
\]
By the Cauchy--Schwarz inequality applied to the shape operator, we have
\begin{eqnarray*}
 |A_H|^2
   &=& \sum_{i,j=1}^m g(A_H(e_i),e_j)^2 \;\ge\; \sum_{i=1}^m g(A_H(e_i),e_i)^2 \\
   &\ge& \frac1m\Big(\sum_{i=1}^m g(A_H(e_i),e_i)\Big)^2 \;=\; m |H|^{4}.
\end{eqnarray*}
where $\{e_1,\ldots,e_m\}$ is an orthonormal frame on $(M,g)$, and we used
$\operatorname{trace}_gA_H=m|H|^2$. Therefore,
$$
m |H|^{4} \le |A_H|^2 \le m\big[1-(p-2)|H|^{2}\big]|H|^{2}.
$$
Since $M$ is proper and $|H|$ is constant, $|H|>0$. Dividing by $m|H|^2$ gives
$|H|^2\le1-(p-2)|H|^2$, i.e., $(p-1)|H|^2\le1$. Hence, $|H|^2\in\big(0,\frac1{p-1}\big]$.
\end{proof}

We conclude by extending the preceding results to compact submanifolds in space forms \cite{cherif2}.

\begin{theorem}\label{th-compact}
Let $(M,g)$ be a compact submanifold of a space form $N(c)$. Assume that $c\leq 0$. Then $(M,g)$ is a bi-$p$-harmonic submanifold if and only if it is minimal.
\end{theorem}


\begin{theorem}\label{th-complete}
Let $(M,g)$ be a complete non-compact bi-$p$-harmonic submanifold in $N(c)$ with $c\le0$.
Assume that there exists a smooth increasing function $f:[0,\infty)\to\mathbb{R}$ with
$f(t)>0$ for $t>0$,  such that
\begin{equation}\label{eq2.0A}
\int_{M}|H|^2 f(|H|^2)\,v^g<\infty .
\end{equation}
Then $(M,g)$ is minimal (hence $p$-harmonic).
\end{theorem}

\begin{proof}
Let $H$ be the mean curvature vector field of $(M,g)$, and let $\rho$ be a smooth
non-negative function with compact support on $M$. We set
\begin{equation}\label{eq2.0}
\xi=\rho^2f(|H|^2)\operatorname{grad}|H|^2 ,
\end{equation}
a smooth vector field with compact support on $M$. Let $\{X_i\}_{i=1}^m$ be a geodesic frame
field at $x\in M$. Using $X\big(f(|H|^2)\big)=f'(|H|^2)X(|H|^2)$, we get
\begin{eqnarray}\label{eq2.3}
\operatorname{div}\xi&=&2\rho f(|H|^2)\langle\operatorname{grad}\rho,\operatorname{grad}|H|^2\rangle
+\rho^2f'(|H|^2)|\operatorname{grad}|H|^2|^2\nonumber\\
&&+\rho^2f(|H|^2)\Delta|H|^2 .
\end{eqnarray}
Let $\Delta^\perp=\operatorname{trace}_g(\nabla^\perp)^2$. The first equation of Theorem \ref{th4} gives
$$\langle\Delta^\perp H,H\rangle=|A_H|^2-m\big[c-(p-2)|H|^2\big]|H|^2.$$
Since $\Delta|H|^2=2\langle\Delta^\perp H,H\rangle+2|\nabla^\perp H|^2$, and by the
Cauchy--Schwarz inequality, $|A_H|^2\ge m|H|^4$, we obtain, since $c\le0$,
\begin{equation}\label{eq2.51}
\Delta|H|^2 \ \ge\ 2m(p-1)|H|^4 + 2|\nabla^\perp H|^2.
\end{equation}
Let $M_+=\{x\in M\,:\,|H|>0\}$. We assume that $M_+\ne\emptyset$, hence $f(|H|^2)>0$ on $M_+$. By Young's
inequality, for every continuous function $\lambda>0$ on $M_+$,
\begin{equation}\label{eq2.5}
-2\rho f(|H|^2)\langle\operatorname{grad}\rho,\operatorname{grad}|H|^2\rangle
\le\lambda\rho^2f(|H|^2)^2|\operatorname{grad}|H|^2|^2+\frac1\lambda|\operatorname{grad}\rho|^2 .
\end{equation}
So, from \eqref{eq2.3}, \eqref{eq2.51} and \eqref{eq2.5}, we deduce on $M_+$
\begin{eqnarray}\label{eq2.6}
&&\rho^2\big\{f'(|H|^2)-\lambda f(|H|^2)^2\big\}|\operatorname{grad}|H|^2|^2
+2m(p-1)\rho^2|H|^4f(|H|^2)\nonumber\\
&&\qquad+2\rho^2f(|H|^2)|\nabla^\perp H|^2-\operatorname{div}\xi
\le\frac1\lambda|\operatorname{grad}\rho|^2 .
\end{eqnarray}
Since $\xi$ is smooth with compact support on $M$, $\int_M\operatorname{div}\xi\,v^g=0$. On $M\backslash M_+$ we have $H=0$, so $|H|^2$ attains its minimum there and $\operatorname{grad}|H|^2=0$. Hence, on $M\backslash M_+$, $\operatorname{div}\xi=\rho^2f(0)\,\Delta|H|^2=2\rho^2f(0)|\nabla^\perp H|^2\ge0$.
Therefore, $-\int_{M_+}\operatorname{div}\xi\,v_g=\int_{M\backslash M_+}\operatorname{div}\xi\,v_g\ge0$. Integrating over $M_+$, we get
\begin{eqnarray}\label{eq2.7}
&&\int_{M_+}\rho^2\big\{f'(|H|^2)-\lambda f(|H|^2)^2\big\}|\operatorname{grad}|H|^2|^2\,v^g
+2m(p-1)\int_{M_+}\rho^2|H|^4f(|H|^2)\,v^g\nonumber\\
&&\qquad+2\int_{M_+}\rho^2f(|H|^2)|\nabla^\perp H|^2\,v^g
\le\int_{M_+}\frac1\lambda|\operatorname{grad}\rho|^2\,v^g .
\end{eqnarray}
A direct calculation shows that
\begin{equation}\label{eq2.8}
|\operatorname{grad}|H|^2|^2\le4|H|^2|\nabla^\perp H|^2,
\end{equation}
on $M_+$, since $X(|H|^2)=2\langle\nabla^\perp_XH,H\rangle$. Take $\lambda=\dfrac1{2|H|^2f(|H|^2)}$, a positive smooth function on $M_+$. By
\eqref{eq2.8} and \eqref{eq2.7} gives
\begin{eqnarray}\label{eq2.9}
&&\int_{M_+}\rho^2f'(|H|^2)|\operatorname{grad}|H|^2|^2\,v^g
+2m(p-1)\int_{M_+}\rho^2|H|^4f(|H|^2)\,v^g\nonumber\\
&&\qquad\le2\int_{M_+}|H|^2f(|H|^2)|\operatorname{grad}\rho|^2\,v^g .
\end{eqnarray}
Let $\rho:M\to[0,1]$ be a smooth cut-off function with $\rho=1$ on $B_R(x)$, $\rho=0$ off
$B_{2R}(x)$ and $|\operatorname{grad}\rho|\le\frac2R$ (since $M$ is complete).
Since $f'\ge0$, \eqref{eq2.9} yields
\begin{equation}\label{eq2.10}
m(p-1)\int_{B_R(x)\cap M_+}|H|^4f(|H|^2)\,v^g
\le\frac4{R^2}\int_{B_{2R}(x)\cap M_+}|H|^2f(|H|^2)\,v^g .
\end{equation}
By \eqref{eq2.0A} the right-hand side tends to $0$ as $R\to\infty$, and $m(p-1)>0$. Hence
\begin{equation}\label{eq2.11}
\int_{M_+}|H|^4f(|H|^2)\,v^g=0 .
\end{equation}
Since $f(|H|^2)>0$ and $|H|>0$ on $M_+$, this contradicts $M_+\neq\emptyset$. Consequently,
$M_+=\emptyset$, i.e., $H=0$ on $M$, and $(M,g)$ is minimal, hence $p$-harmonic.
\end{proof}


\begin{remark}
Theorem \ref{th-complete} is considered as an affirmative answer, under the condition
(\ref{eq2.0A}), to the generalized global version of Chen's biharmonic conjecture
(see \cite{AM,CMP,chen,NU2}). For $p=2$, bi-$p$-harmonic submanifolds are biharmonic
submanifolds, inequality (\ref{eq2.51}) becomes
$\Delta|H|^2\ge2m|H|^4+2|\nabla^\perp H|^2$, and Theorem \ref{th-complete} gives the result
of Mohammed Cherif \cite{cherif3} for biharmonic submanifolds of a space form $N(c)$ with $c\leq0$.
\end{remark}

\begin{conjecture}[Bi-$p$-harmonic conjecture for $c\leq 0$]\label{conj-nonpositive}
Let $(M,g)$ be a submanifold of a space form $N(c)$ with $c\leq 0$, and let $p\geq 2$. If $(M,g)$ is bi-$p$-harmonic, then $(M,g)$ is minimal.
\end{conjecture}

\begin{conjecture}[Bi-$p$-harmonic conjecture for the sphere]\label{conj-sphere}
Let $(M,g)$ be a submanifold of the sphere $\mathbb{S}^n$, and let $p\geq 2$. If $(M,g)$ is bi-$p$-harmonic, then $(M,g)$ has constant mean curvature.
\end{conjecture}


As a direct consequence of Theorem \ref{th4}, we obtain the following intrinsic characterization of bi-$p$-harmonic hypersurfaces in space forms \cite{MM2}.

\begin{theorem}\label{th-hypersurface}
Let $(M,g)$ be an $m$-dimensional hypersurface of a space form $N(c)$ with mean curvature vector field $H=f\eta$, where $f$ is the mean curvature function of $(M,g)$ with respect to the unit normal vector field $\eta$. Then $(M,g)$ is bi-$p$-harmonic if and only if the following system is satisfied
\[
\left\{
\begin{array}{l}
\displaystyle
-\Delta^M f+\left(|A|^2-mc\right)f+m(p-2)f^3=0,\\[2ex]
\displaystyle
2A(\operatorname{grad}^M f)+\bigl[m+2(p-2)\bigr]f\,\operatorname{grad}^M f=0,
\end{array}
\right.
\]
where $A$ denotes the shape operator associated with the unit normal vector field $\eta$.
\end{theorem}

The following theorem is an analogue of the classical Chen conjecture for surfaces in the Euclidean space $\mathbb{R}^3$ \cite{CI}. It shows that every bi-$p$-harmonic surface in $\mathbb{R}^3$, with $p\geq 2$, is minimal.

\begin{theorem}\label{surface}
Let $(M, g)$ be a surface of Euclidean space $\mathbb{R}^3$ with mean curvature vector field $H = f\eta$. Assume that $p\geq 2$. Then $(M,g)$ is a bi-$p$-harmonic surface if and only if $f=0$.
\end{theorem}

\begin{proof}
Consider the case where $f$ is constant, and hence the second equation in Theorem \ref{th-hypersurface} is automatically satisfied.
Moreover, the first equation reduces to $|A|^2 f+ 2(p - 2)f^{3} = 0,$ and multiplying by $f$ gives
$$|A|^2 f^{2}+ 2(p - 2)f^{4} = 0.$$
Since $p\ge2$, both terms on the left-hand side are nonnegative, so each must vanish. In particular, $|A|^2f^2=0$. Since $f=\frac{k_1+k_2}{2}$, we have $$|A|^2=k_1^2+k_2^2\geq \frac{(k_1+k_2)^2}{2}=2f^2,$$ hence $|A|^2f^2\geq 2f^4$. Therefore $2f^4\le 0$, and so $f=0$.
Now, we assume there exists an open set $U=\{x\in M\,|\,(\operatorname{grad}^M f)(x)\neq0\}$. From the second equation in Theorem \ref{th-hypersurface}, we get
$$A(\operatorname{grad}^M f)  =-  (p-1) f \operatorname{grad}^M f .$$
Hence, $\operatorname{grad}^M f$ is an eigenvector of the shape operator. Choose an orthonormal principal frame $\{e_1,e_2\}$ on $(M,g)$ such that
$e_1=\frac{\operatorname{grad}^M f}{|\operatorname{grad}^M f|}$ on $U$. Observe that, $A(e_1)=k_1\,e_1$ and $A(e_2)=k_2\,e_2$, with
$k_1=-  (p-1) f$. It follows that from $f=(k_1+k_2)/2$, that $k_2=(p+1) f$.
Using the first equation in Theorem \ref{th-hypersurface}, together with $|A|^2=k_1^2+k_2^2$, we obtain
\begin{equation}\label{eq-surface-1}
f\Delta^M(f)-2\left(p^2+p-1\right)f^4=0.
\end{equation}
From the definition of the Laplacian of the function $f$, together with the assumption $e_2(f)=0$, and noting that for principal directions we have the standard identities $\nabla^M_{e_1}e_1=\omega_{11}^2 \,e_2$ and $\nabla^M_{e_2}e_2=\omega_{22}^1\, e_1$, we obtain
$$\Delta^M(f)=e_1\left(e_1(f)\right)-\omega_{22}^1\,e_1(f).$$
Using the Codazzi formula $(\nabla A)(e_1,e_2)=(\nabla A)(e_2,e_1),$ with
$\nabla^M_{e_1}e_2=\omega_{12}^1 \,e_1$ and $\nabla^M_{e_2}e_1=\omega_{21}^2\, e_2$, and using
$\omega_{21}^2=-\omega_{22}^1$, we get $e_1(k_2)=(k_2-k_1)\,\omega_{22}^1$, i.e.,
\begin{equation}\label{eq-omega}
(2p+2)\,e_1(f)=4pf\,\omega_{22}^1.
\end{equation}
Therefore, equation (\ref{eq-surface-1}) becomes
\begin{eqnarray}\label{eq-surface-2}
&& fe_1\left(e_1(f)\right)-\frac{p+1}{2p}\,e_1(f)^2-2\left(p^2+p-1\right)f^4=0.
\end{eqnarray}
Hence, along the integral curves of $e_1$, it follows from \eqref{eq-surface-2} that
\begin{eqnarray}\label{eq-surface-3}
&& ff''-\frac{p+1}{2p}\,(f')^2-2\left(p^2+p-1\right)f^4=0.
\end{eqnarray}
Note that (\ref{eq-surface-3}) is of the form $ff''+\alpha_1 \,(f')^2-\beta_1 f^4=0$, with $\alpha_1=-\frac{p+1}{2p}$ and $\beta_1=2(p^2+p-1)$. Since $p\geq2$, we have $\alpha_1\neq-2$. Therefore,
\begin{equation}\label{eq-f'1}
    (f')^2=\frac{\beta_1}{\alpha_1+2}f^4+C_1 f^{-2\alpha_1},
\end{equation}
for some constant $C_1$.
Using the Codazzi formula $(\nabla A)(e_1,e_2)=(\nabla A)(e_2,e_1),$ we get also $0=e_2(k_1)=(k_2-k_1)\,\omega_{12}^1$. Hence,
$\omega_{12}^1=-\omega_{11}^2=0$. Applying the Gauss equation $$g(R^M(e_1,e_2)e_1,e_2)=g(A(e_1),e_2)g(A(e_2),e_1)-g(A(e_1),e_1)g(A(e_2),e_2),$$
and using the definition of the curvature $R^M$ with $\omega_{21}^2=-\omega_{22}^1$, we obtain $k_1k_2=e_1(\omega_{22}^1)-(\omega_{22}^1)^2$.
Substituting \eqref{eq-omega} yields
\begin{eqnarray}\label{eq-surface-4}
&&\frac{p+1}{p}ff''-\frac{(p+1)(3p+1)}{2p^2}(f')^2+2(p^2-1)f^4=0.
\end{eqnarray}
Dividing \eqref{eq-surface-4} by $\frac{p+1}{p}$ gives
\begin{equation}\label{eq-surface-4b}
ff''-\frac{3p+1}{2p}(f')^2+2p(p-1)f^4=0 .
\end{equation}
Subtracting \eqref{eq-surface-4b} from \eqref{eq-surface-3} yields $(f')^2=2(2p^2-1)f^4$.
Differentiating along the integral curve of $e_1$, where $f'\neq0$, gives
$f''=4(2p^2-1)f^3$. Substituting into \eqref{eq-surface-3}, we obtain
\[
\frac{(p-1)(4p^2-1)}{p}\,f^4=0 ,
\]
which is impossible since $f\neq0$ on $U$ and $p\ge2$. Hence $U=\emptyset$,
so $f$ is constant, and the first step gives $f=0$.
\end{proof}

\begin{conjecture}[Bi-$p$-harmonic conjecture for hypersurfaces]\label{conj-hypersurface}
Let $(M,g)$ be an $m$-dimensional hypersurface of the Euclidean space $\mathbb{R}^{m+1}$, and let $p\geq 2$. If $(M,g)$ is bi-$p$-harmonic, then $(M,g)$ is minimal.
\end{conjecture}

\subsection*{Conflict of interest} The authors declare no conflict of interest.

\subsection*{Data availability} Not applicable.


\end{document}